\documentclass[reqno]{amsart}
\usepackage{url}
\usepackage[pdftex,pagebackref=true,colorlinks=true]{hyperref}

\usepackage{geometry}
\usepackage{amsmath, amssymb,amsfonts,amsthm, stmaryrd, tikz, tikz-cd}
\usepackage{cleveref}
\usepackage{epigraph}
\usepackage[all,curve]{xy}
\theoremstyle{definition}
\newtheorem{theorem}{Theorem}[section]

\newtheorem{definition}[theorem]{Definition}
\newtheorem{question}[theorem]{Question}

\newtheorem{lemma}[theorem]{Lemma}

\newtheorem{corollary}[theorem]{Corollary}
\newtheorem{claim}[theorem]{Claim}
\crefname{theorem}{theorem}{theorems}
\crefname{proposition}{proposition}{propositions}
\crefname{definition}{definition}{definitions}
\crefname{question}{question}{questions}
\crefname{example}{example}{examples}
\crefname{lemma}{lemma}{lemmas}
\crefname{conjecture}{conjecture}{conjectures}
\crefname{corollary}{corollary}{corollaries}
\crefname{claim}{claim}{claims}
\newcommand{\ra}{\rightarrow}

\newcommand{\halts}{\!\!\downarrow}
\newcommand{\divs}{\!\!\uparrow}
\newcommand{\upto}{\upharpoonright}
\newcommand{\MIN}{\mathrm{MIN}}

\newcommand{\FIN}{\mathrm{FIN}}

\makeatletter
\newtheorem*{rep@theorem}{\rep@title}

\makeatother

\begin{document}
 \title{On Meyer's Minimal Indices Question} 
\author{David J. Webb}
\address{Chaminade University of Honolulu}
\email{david.webb@chaminade.edu}

\epigraph{Minimum wage! HYAH!}{They Might Be Giants}
 \date{\today}
\begin{abstract} In 1972, Meyer showed that the set of minimal indices $\MIN_\varphi$ of any acceptable numbering $\varphi$ is Turing equivalent to $K'$, and asked whether the same holds for truth-table equivalence. We answer this question negatively by providing an acceptable numbering such that $K'\equiv_\mathrm{wtt}\MIN_\varphi$, but $K\nleq_{\mathrm{tt}}\MIN_\varphi$.
\end{abstract}
\maketitle

\section{Introduction}
Much (if not most) of classical computability theory is independent of our model of computation.
For instance, Rice's Theorem tells us that all nontrivial semantic properties of programs are undecidable.
Thus the study of the subject generally proceeds by fixing a universal Turing machine $U$ and a numbering of its programs $\left(\varphi_e\right)_{e\in\omega}$, then getting to work.
This dodges the ``machine-dependence bullet'', as Downey and Hirschfeldt memorably put it \cite[Chapter 15]{DaH}.

What if we bite this bullet, rather than dodge it?
Having fixed a numbering of programs and a partial computable $f$, it is natural to ask\begin{center}
    What is the least index of a program that computes $f$?
\end{center}
By the Recursion Theorem, the decision problem of determining whether a given index is minimal is of course undecidable for every numbering we might reasonably use.
But how does this difficulty depend on our choice of numbering?
To be precise:

\begin{definition}
    A \emph{numbering} is a sequence $\varphi=(\varphi_e)_{e\in\omega}$ of unary partial computable functions.
    A numbering is \emph{computable} iff the function $(e,x)\mapsto\varphi_e(x)$ is partial computable.
\end{definition}

\begin{definition}
    A computable numbering $\varphi$ is \emph{acceptable} iff for every computable numbering $\psi$ there is a computable function $f$ such that $\varphi_{f(e)}=\psi_e$ for all $e$.
\end{definition}

\begin{definition} For a numbering $\varphi$, its set of \emph{minimal indices} is
\[
\MIN_\varphi = \{e\mid(\forall j < e) \left[\varphi_j\neq\varphi_e\right]\}.
\]
\end{definition}

The study of $\MIN_\varphi$ dates back to the 1960s, arising from investigations into the size of programs.
In 1967, Blum showed that $\MIN_\varphi$ is immune for every acceptable numbering $\varphi$ \cite[Theorem~1]{Blum}.

An upper bound on the complexity of $\MIN_\varphi$ follows readily from its definition: since inequality of c.e.~sets is $\Sigma^0_2$, so is membership in $\MIN_\varphi$ for any computable $\varphi$.
Thus $\MIN_\varphi\leq_1 K'$. In 1972, Meyer showed that $K'\leq_T\MIN_\varphi$ for every acceptable $\varphi$, so that $K'\equiv_T\MIN_\varphi$ \cite[Theorem~7]{Meyer}.\footnote{Throughout, $K$ is the halting problem, the set of indices $e$ such that $\theta_e(e)\halts$, and $K'$ is its first Turing jump.
The choice of acceptable numbering $\theta$ here is immaterial, as these sets are 1-complete for $\Sigma^0_1$ and $\Sigma^0_2$, respectively.}

Rogers' Isomorphism Theorem tells us that the index sets of any fixed semantic property are computably isomorphic across acceptable numberings.
Young showed, however, that this need not hold for sets of minimal indices \cite[Theorem~6]{Meyer}.
Meyer ended his paper with two questions:

\begin{question}\label[question]{MeyerQ1}
    For acceptable numberings $\varphi$ and $\psi$, is $\MIN_\varphi\equiv_m\MIN_\psi$?
\end{question}

\begin{question}\label[question]{MeyerQ2}
    Is $\MIN_\varphi\equiv_{\mathrm{tt}}K'$ for every acceptable numbering $\varphi$?
\end{question}

\Cref{MeyerQ1} received two independent negative answers in 1977 \cite[p.~372]{Mar79}.
Marand{\v z}jan~\cite[p.~130]{Mar77} constructed acceptable $\varphi$ and $\psi$ with $\MIN_\varphi\perp_{c}\MIN_\psi$, while Kinber~\cite[p.~201]{Kinber} obtained a pair with $\MIN_\varphi\perp_{\mathrm{btt}}\MIN_\psi$.
Kinber also noted that there is an acceptable $\varphi$ for which $\MIN_\varphi\equiv_{\mathrm{tt}}K'$~\cite[\S6]{Kinber}.
Thus \Cref{MeyerQ2} is equivalent to asking whether the truth-table degree of $\MIN_\varphi$ is independent of the choice of acceptable $\varphi$.
Much less was known about arbitrary acceptable $\varphi$: Meyer's results together give $K<_{\mathrm{wtt}}\MIN_\varphi$ \cite[Theorems~2.11 and 2.13]{S}, while Fenner and Schaefer~\cite[Corollary~4.7]{FS} showed that $K\nleq_{\mathrm{btt}}\MIN_\varphi$.

Others have weakened the notion of equivalence at play, studying minimality with respect to coarser equivalence relations such as equality of domains or mere agreement at input~$0$.
Marand{\v z}jan \cite[Proposition~2]{Mar79} showed that a pair of acceptable numberings can have $\MIN_\varphi\perp_c\MIN_\psi$ while their corresponding sets of minimal domain indices are identical.
Teutsch~\cite[Corollary~3.8]{T} constructed a single acceptable numbering for which the original set of minimal indices and its two variants have truth-table degrees $K'$, $K'$, and $K$, respectively.
In 2012, Stephan and Teutsch~\cite[Theorem~2.3(i)]{ST} showed that the last of these variants, the set of \emph{shortest descriptions}, can be truth-table incomplete, describing this result as ``progress towards Meyer's problem.''\footnote{I encountered this paper while working on an entirely unrelated piece of computability theory - I had been searching for previous references to $\Pi^0_1$-immunity. Meyer's problem appears there as Question~1.1, which sparked my interest in sets of minimal indices.}

Teutsch and Zimand revisited \Cref{MeyerQ2} in their 2016 survey \cite{TZ}, and it was still listed as open as recently as 2025 \cite{C}.

Schaefer observed~\cite[\S8]{S} that for every acceptable $\varphi$, we have $\MIN_\varphi\equiv_{\mathrm{tt}}K'$ iff
\[
    K\leq_{\mathrm{tt}}\MIN_\varphi
    \quad\text{and}\quad
    K'\leq_{\mathrm{wtt}}\MIN_\varphi.
\]
We will construct an acceptable $\varphi$ such that the former fails but the latter holds.
\section{Additional Background and Notation}\label{sec:back}
General computability-theoretic background can be found in \cite{Soare}.

Fix a background acceptable numbering $\theta$. As is standard, we write $W_e$ for the domain of the $e$th partial computable function $\theta_e$. When the specific numbering $\varphi$ is relevant, we write $W_e^\varphi$ instead. For partial functions $f$ and $g$, write $f(x)\simeq  g(x)$ if both computations diverge or converge to the same value, and write $f\preceq g$ if $g$ extends $f$. If the extension is proper, write $f\prec g$.

For a reducibility $\leq_r$, we write $\equiv_r$, $<_r$ and $\perp_r$ for mutual reducibility, strict reducibility, and incomparability, respectively. 
Recall that truth-table reductions are Turing reductions that are total on all oracles, while their weak cousins are Turing reductions $A\leq_T B$ with computably bounded use.
Without loss of generality, we will assume that the computable use bound of a weak truth-table reduction is respected on every oracle, by stipulating divergence whenever a computation attempts to query beyond this bound.

We can also view these definitions in terms of their namesake tables.
For a tt-reduction $\Gamma$, fix finitely many inputs $x_0,\ldots,x_{b-1}$, and let $u$ be a common bound on the use of $\Gamma$ on these inputs (over all oracles).
We can effectively obtain the table of the function
\[
\begin{aligned}
F\colon 2^u&\longrightarrow 2^b\\
\sigma&\longmapsto
\bigl(\Gamma^\sigma(x_0),\ldots,\Gamma^\sigma(x_{b-1})\bigr).
\end{aligned}
\]
If $\Gamma$ is instead a weak truth-table reduction, then the induced table $F$ may be partial, since computations need only converge given the oracle witnessing the reduction.
\subsection{An example} 
To illustrate how partial tables arise, consider Meyer's proof that $K\leq_{\mathrm{wtt}}\mathrm{MIN}_\varphi$ for every acceptable $\varphi$, as presented by Schaefer \cite[Theorem~2.11]{S}.
\begin{proof}
Let $K_s = \{e\mid \theta_{e, s}(e)\halts\}$, so that $K_s\nearrow K$, and let $a$ be the least $\varphi$-index of the function which converges nowhere.
By the acceptability of $\varphi$, we can fix a computable function $p$ such that
\[
\varphi_{p(e)}(s) \simeq \theta_{e, s}(e).
\]

The domain of this function encodes the stage at which $e$ enters $K$, i.e.\ $W^\varphi_{p(e)} =  [s, \infty)$ if $e$ enters $K$ at stage $s$, and is empty otherwise.
Unfortunately, we cannot simply wait for $\varphi_{p(e)}$ to converge somewhere: if $e\not\in K$, we will wait forever.
But with oracle access to $\MIN_\varphi$, we can write a list of all minimal indices which are at most $p(e)$.
One of these will be the least index for $\varphi_{p(e)}$, though we don't know which.
But remarkably, this list suffices to compute a stage $t$ when $K_t(e) = K(e)$.

Discard $a$ from the list if it appears there.
Then we can enumerate the remaining $W^\varphi_j$ in parallel until a stage $t$ when each can be seen to contain some $x_j\leq t$.

Certainly if $e\not\in K$, then $e\not\in K_t$.
Suppose instead that $e$ enters $K$ at stage $s$.
Then the minimal index $i$ of $\varphi_{p(e)}$ remains on our list, since it is not $a$: $W_i^\varphi = W_{p(e)}^\varphi = [s,\infty)$.

By our choice of $t$, we have witnessed $\varphi_i(x_i)\halts$ for some $x\leq t$. Thus $s\leq x_i\leq t$, so that $e\in K_t$.

Altogether $K(e) = K_t(e)$.
Since we only needed $\MIN_\varphi\upto (p(e)+1)$ to determine $K(e)$, the above reduction is computably bounded, as required.
\end{proof}

Let $\Gamma$ be the weak truth-table procedure described above, witnessing $\Gamma^{\mathrm{MIN}_\varphi}=K$.
Consider the table $F_e\colon 2^{p(e)+1}\rightharpoonup 2$ induced by $\Gamma$ on input $e$.
For any oracle $X$,
\[
F_e\bigl(X\upharpoonright(p(e)+1)\bigr)\simeq\Gamma^X(e).
\]
In general, given $\sigma\in 2^{p(e)+1}$, we form our list by taking those indices $j$ for which $\sigma(j)=1$ (again discarding $a$ if it appears).
We then proceed exactly as in the proof above.
In particular,
\[
F_e(\sigma)\halts
\quad\Longleftrightarrow\quad
(\forall j\leq p(e))
\bigl[(j\neq a\land \sigma(j)=1)
\Rightarrow W_j^\varphi\neq\emptyset\bigr].
\]
The oracle $X=\MIN_\varphi$ served dual purposes.
First, it guaranteed that at some stage $t$, we could witness the nonemptiness of each domain from our list.
Second, it ensured that if $e$ were ever to enter $K$, it would have done so by then.

Suppose we instead use the oracle $X=\emptyset$.
Then we lose the second guarantee: the list is empty, so our stopping condition is vacuously true at $t=0$. Thus
\[
F_e\left(0^{p(e)+1}\right) = \Gamma^\emptyset(e) = K_0(e) = 0
\]
and the reduction gives the wrong answer for any $e\in K$.

If instead $X=\omega$, we lose the first guarantee.
There must be some $e\notin K$ with $p(e)\neq a$, lest $K=\{e\mid p(e)\neq a\}$ be computable.
For such an $e$, $p(e)$ is on our list, but $W_{p(e)}^\varphi = \emptyset$.
Thus the search for $t$ never terminates, and $F_e\left(1^{p(e)+1}\right)\divs$.
Thus $\Gamma$ is not a truth-table reduction.
\section{Truth-table incompleteness}\label{sec:tt-incomplete}
If we provide Meyer's reduction with an ersatz oracle, we can hardly complain if it gives us an incorrect answer in return.
Can we always guarantee that it will give us \emph{some} answer, perhaps by asking different questions?
Unfortunately, no.

\begin{theorem}\label[theorem]{thm:tt-incomplete}
There is an acceptable numbering $\varphi$ such that
\[
    K\nleq_{\mathrm{tt}}\MIN_\varphi
    \qquad\text{and}\qquad
    \MIN_\varphi\equiv_{\mathrm{wtt}}K'.
\]
\end{theorem}


Let us first describe the proof strategy in broad strokes, before wading into the technical details.
Recall that $\FIN = \{e : |W_e|<\infty\} \equiv_1 K'$, and abbreviate $M=\MIN_\varphi$.

We will construct an acceptable numbering $\varphi$ together with a c.e.\ set $D$ such that
\[
D\nleq_{\mathrm{tt}}M
\qquad\text{and}\qquad
\mathrm{FIN}\leq_{\mathrm{wtt}}M.
\]
Since $D\leq_1 K$ and $M\leq_1 K'$, this suffices.

Naively, these objectives appear at odds with each other.
If we cavalierly code $\FIN$ into $M$ by computably assigning distinct indices $e_n$ to record $\FIN(n)$, then $K'\leq_1 M$, contrary to our purposes.\footnote{In fact, such an assignment would already contradict Blum's immunity theorem~\cite[Theorem~1]{Blum}: pad an index for the empty set.}
We could be a little more careful and, as in \cite[Theorem~2.17]{S}, uniformly compute finite sets $F_n$ such that
\[
    n\in\FIN\iff M\cap F_n\neq\emptyset.
\]
But this would still give us $K'\leq_{\mathrm{tt}}M$.

Fortunately, we can combine these approaches by assigning to each $n$ a finite set of \emph{candidates} for $e_n$, and relying on $M$ to tell us which one to use.
More formally, we will computably partition $[2, \infty)$\footnote{We reserve $0$ and $1$ for the nowhere defined function and the total zero function, respectively.} into finite intervals $I_n = [p_n, p_{n+1})$, and encode $\mathrm{FIN}(n)$ somewhere in $I_{2n+1}$.
To ensure acceptability, we will also reserve the last index of $I_{2n}$ for $\theta_n$.

Before we can even get off the ground, we are faced with a fundamental obstacle: there is no uniformly computable listing of the truth-table reductions, merely an effective listing of partial computable procedures for producing truth tables.
When a procedure finally produces its tables, diagonalizing against it may force changes in intervals on which other requirements have acted in the meantime. We thus organize our diagonalization requirements $R_e$ in a finite-injury priority argument.\footnote{Is it really a computability theory paper without \emph{some} kind of injury argument?}
Our organization will ensure that injuries are never fatal - each $R_e$ can act at most once, and otherwise does not interfere.
Indeed, we will see that we may revise our plans for $I_n$ at most $2n+2$ times, so we can leave enough room to maneuver in advance.

\subsection{The Shape of \texorpdfstring{$\MIN_\varphi$}{MIN\string_\unichar{966}}}\label[section]{sec:MIN} For the moment, let us ignore the difficulty of constructing $\varphi$, and focus on what we want $\MIN_\varphi$ to look like.

For $R_e$ to diagonalize against a tt-reduction $\Gamma$, we will pick a fresh input $n$ and check the truth table $F:2^u\ra 2$ that $\Gamma^X(n)$ uses.
We must ensure that $D(n)\neq F(M\upto u)$, which would be easy if we had oracle access to $M$. 
Fortunately $\varphi$ is still under construction: if we can arrange for $M\upto u$ to be some predetermined $\sigma$, then we would merely set $D(n) = 1 - F(\sigma)$.
This is too much to ask for, of course, but we can actually make do with considerably less.

View $F$ as a \emph{coloring} of $2^u$, with each string $\sigma$ having the color $F(\sigma)$.
In the present case, we have a palette of only two colors, 0 and 1, and we need only control the color of $M\upto u$.
Unfortunately, we have no control over the queries $\Gamma^X(n)$ makes: the reduction may ask about bits $M(x)$ which we can neither predict nor prescribe.
We could try to scan through fresh $n$ to find a more desirable truth table, but there is no guarantee we would ever find one.
Instead, we can play a combinatorial trick: rather than force a specific color, we can expand our palette and \emph{exclude} several.

For example, suppose that on two fresh inputs $x_0$ and $x_1$, $\Gamma$ induces the same table $F(\sigma)=\sigma(j)$ for some $j<p$, where $p$ bounds the bits we cannot change.
To control either of these computations, we would need control over the $j$th bit of $M$.
Consider instead the table induced by $\Gamma$ on both inputs simultaneously,
\[
\begin{aligned}
G\colon 2^p&\longrightarrow 2^2\\
\sigma&\longmapsto (\sigma(j),\sigma(j)).
\end{aligned}
\]
To determine the color of $M\upharpoonright p$ under $G$, we still require control over $M(j)$.
But we don't need any control over $M$ to exclude a color: now the available colors are $00$, $01$, $10$, and $11$, but only two of these appear in the range of $G$.
Thus we can diagonalize against $\Gamma$ by setting $D(x_i) = i$.

In general, we may wish to leave the first $N$ intervals of $M$ undisturbed, giving up control of $p_N$ bits of $M$.
These bits can give rise to at most $2^{p_N}$ distinct colors, so to obtain a sufficiently large palette, we will consider $p_N+1$ fresh inputs simultaneously.

In~\cite[proof of Theorem 4.2.6]{DJW}, 
a collection of oracle bits $C$ was said to \emph{control} a computation $\Phi^X(n)$ if the bits of $C$ could be chosen to determine $\Phi^X(n)$ regardless of the other bits queried.
Here, we wish to control the dependence of the output \emph{as a function of} the first $p$ input bits.
By ensuring that many different assignments of the remaining bits determine the same function, we will have the flexibility to make changes without damaging the diagonalization.

\begin{lemma}\label[lemma]{lem:coloring}
Given $p,q,k\in\omega$ with $q\geq 1$ and $k\geq 2$, we can effectively choose $d$ with the following property.
From any truth table
\[
    F\colon 2^u\longrightarrow 2^q,\qquad u\geq p,
\]
and any set $S\subseteq[p,u]$ with $|S|\geq d$, we can effectively obtain a truth table
$G\colon 2^p\longrightarrow 2^q$ and a set $H\subseteq S$ with $|H|\geq k$ such that for every $\sigma\in 2^p$ and every $i<j$ in $H$
\[
    F(\sigma 0^{i-p}1^{j-i}0^{u-j})=G(\sigma).
\]
\end{lemma}
\begin{proof}
Thus far we have viewed truth tables as colorings.
We will now use truth tables as colors.

There are $C=2^{q2^p}$ truth tables from $2^p$ to $2^q$.
For each $i<j$ in $S$, color the pair $\{i,j\}$ by the
truth table
\[
    G_{i,j}\colon \sigma\longmapsto
    F(\sigma 0^{i-p}1^{j-i}0^{u-j}).
\]
For sufficiently large $S$, the finite Ramsey theorem for pairs guarantees the existence of a homogeneous set $H\subseteq S$ of size $k$.
The standard upper bound 
allows us to take $d=C^{C(k-1)}$.

We can thus find $H$ by exhaustive search, and its
common color is the desired table $G$.
\end{proof}

A similar argument appears in Lachlan's construction of a wtt-complete, tt-incomplete c.e.\ set $W$~\cite[pp.~431--432]{Lachlan75}.
Lachlan arranges that $W$ meets each interval in an initial segment.
In our notation, he finds a large set $H$ and a truth table $G$ such that
\[
G(\sigma)=F(\sigma1^{j-p}0^{u-j})
\]
for every $\sigma\in 2^p$ and $j\in H$.

This is not sufficient control for our purposes --- if $M$ met each $I_n$ in a nonempty initial segment, then every $p_n$ would be minimal, contrary to Blum's immunity theorem.
We therefore require control over the left endpoint of the block of $1$s in addition to the right.

We will leave the first $N$ intervals undisturbed when diagonalizing against $\Gamma$, but make no promises about the intervals beyond.
Applying \Cref{lem:coloring} handles the furthest interval queried, so repeated applications then give us a truth table $G$ depending only on bits below $p_N$, against which we can diagonalize.

The lemma leaves us with rather a lot of freedom: in each $I_n$, \emph{any} two elements of $H$ could serve as the endpoints of our block of $1$s. In particular, we will pick the greatest $a < b < c$ in $H$ and work to ensure either
\begin{equation}\label{eq:cases}
    M\cap I_n=[a,b)\qquad\text{or}\qquad M\cap I_n=[a,c).
\end{equation}
These are indistinguishable to $\Gamma$ on our chosen inputs, so either will suffice.
Usefully, however, they differ at $b$.
Thus for $n=2m+1$, we can encode $M(b) = \FIN(m)$ by working to arrange that
\[
M\cap I_{2m+1} = \begin{cases}
[a, c) & |W_m|<\infty\\
[a, b) & |W_m|=\infty.
\end{cases}
\]
As we will see when we discuss the priority argument, we may have to change our choice of triple finitely often.
We require that any replacement $a'<b'<c'$ have $c'<a$, ensuring that triples are pairwise disjoint.
A similar strategy appears in Stephan and Teutsch's construction of a tt-incomplete set of shortest descriptions \cite[proof of Theorem~2.3(i)]{ST}, where the block of $1$s in each interval likewise moves to the left.

Thus given $\MIN_\varphi$, we can compute $\FIN(m)$ by finding the least $a\in\MIN_\varphi~\cap~I_{2m+1}$, running the construction until the unique triple $(a, b, c)$ is chosen, and querying $\MIN_\varphi(b)$.
Notably, this is only a wtt reduction: although the oracle queries in this computation are bounded by $p_{2m+2}$, another oracle may have its first $1$ in $I_{2m+1}$ in a position $a$ such that no triple $(a, b, c)$ is ever chosen.
\subsection{Building \texorpdfstring{$\varphi$}{\unichar{966}}} Now let us construct the $\varphi$ we need to ensure $\MIN_\varphi$ has the form we desire.

Fix $n$, and suppose our currently chosen triple in $I_n$ is $a<b<c$.

Let $Z_a$ be the restriction of $\varphi_1$ (the constant zero function) to the $a$th column, and let $Z_{a,k}$ be its restriction to the first $k$ elements of that column.
That is,
\[
    \operatorname{dom} Z_{a, k} = \{\langle a,i\rangle\mid i<k\}
\]
so that $Z_{a, k} \prec Z_a \prec \varphi_1$.

No matter which disjunct of \eqref{eq:cases} we realize, each index in $[a, b)$ must be minimal.
We thus set $\varphi_a = Z_a$ and assign each index in $(a, b)$ a distinct, proper restriction of $Z_a$.

The indices in $[b, c)$, however, may need to be made non-minimal in the limit. 
We thus also assign them distinct proper restrictions of $Z_a$, but we may extend their domains by one value as often as we like.
Thus after any finite number of extensions, these functions will remain distinct, while if we extend infinitely often, they all agree with $\varphi_a$.

There is one exception to this scheme, in intervals $I_{2m}$.
As we have reserved the last index of $I_{2m}$ for $\theta_m$, we must ensure this index is non-minimal, which we do by putting $\varphi_b = \theta_m$.
In doing so, we relinquish control over the minimality of $b$, which now depends on whether $\theta_m$ agrees with some earlier function, regardless of how many extensions we make.
Fortunately, either possibility is consistent with \eqref{eq:cases}, provided we can ensure that the indices in $(b, c)$ are minimal iff $b$ is.

After $r$ extensions, we are enumerating the following functions at the indicated indices $x$:
\[
\begin{array}{c|cccc}
    & x=a & a<x<b & x=b & b<x<c \\ \hline
    I_{2m+1} & Z_a & Z_{a,x} & Z_{a,b+r} & Z_{a,x+r} \\[2pt]
    I_{2m}   & Z_a & Z_{a,x} & \theta_m  & Z_{a,x+r}
\end{array}
\]

Observe that for any fixed $r$, the proper restrictions of $Z_a$ now form a strictly increasing chain under inclusion, and so have pairwise distinct domains.
On the other hand, extending a restriction infinitely often would turn it into $Z_a$.

To establish the minimality of our indices, suppose that at $x$ we are enumerating $Z_a$ or a restriction thereof.
The domain of $\varphi_x$ is non-empty and contained inside the $a$th column, while $\operatorname{dom}\varphi_0 = \emptyset$ and $\operatorname{dom}\varphi_1=\omega$, so $\varphi_x$ is neither of those functions. 

Suppose that at some $y < a$ we have begun enumerating some $Z_d$ or $Z_{d, k}$. As $d$ belongs to some disjoint triple, $d\leq y < a$.
Now $\langle d,0 \rangle$ witnesses the disagreement of $\varphi_y$ and $\varphi_x$, as the former converges at this input while the latter diverges.

The only remaining possibility to exclude is that $\theta_j = \varphi_x$. Since we copy $\theta_j$ into $I_{2j}$, it suffices to consider $2j\leq n$.
Observe that if $\theta_j(\langle d,i\rangle)\halts$, then $\theta_j$ can agree with $Z_a$ (or one of its restrictions) only if $d=a$.
In the course of our construction, we will therefore record the column of the first input on which we see each $\theta_j$ converge (breaking ties by taking the least such input).
Then when choosing a triple $a<b<c$ for $I_n$, we will disallow $a$ to be a column we have already recorded by $\theta_j$ with $2j\leq n$.
Additionally, if another such $\theta_j$ ever causes us to record $a$, we will abandon the triple and choose another.

For the last chosen triple $a<b<c$, each $\theta_j$ under consideration is therefore either nowhere defined or defined on some input outside column $a$.
In either case it disagrees with $Z_a$ and its nonempty restrictions.

Now the indices in $[a, b)$ are minimal, while those in $[b, c)$ will be minimal iff we extend their domains finitely often.
It remains only to describe when we perform these extensions.

In $I_{2m+1}$, increment $r$ by 1 whenever a new element enters $W_m$. Then we will extend finitely many times iff $m\in\FIN$.

In $I_{2m}$, we wish to make finitely many extensions precisely when $b\in M$, so that $M(b) = M(x)$ for $x\in(b, c)$. To that end, a technical lemma:

\begin{lemma}\label[lemma]{lem:restrict}
Let $\varphi$ be a computable numbering.
From an enumeration of the triples $(i,x,y)$ with
$\varphi_i(x)=y$, we can, uniformly in $e$, enumerate
a set $V_e$ such that
\[
    |V_e|<\infty
    \quad\Longleftrightarrow\quad e\in\MIN_\varphi.
\]
\end{lemma}

This lemma follows by a slight modification of the standard proof that $\left(\Sigma^0_2, \Pi^0_2\right)\leq_1 (\FIN, \mathrm{TOT})$ \cite[Theorem~4.3.2]{Soare}\footnote{In Soare's proof, put $A = \MIN_\varphi$, and change $y\leq u$ to $y < u$.}.
It is nevertheless worth checking that the $V_e$ can be enumerated in the course of constructing $\varphi$ (in the standard proof, it suffices to obtain indices for the corresponding functions in a fixed acceptable numbering $\theta$). We do so in the appendix.

Now in $I_{2m}$, increment $r$ whenever a new element enters $V_b$, so that for every $x\in(b, c)$, we copy $M(b)$ without ever determining its value.

To summarize:
\begin{lemma}\label[lemma]{lem:triple}
Suppose that we eventually settle on a triple $a<b<c$ in $I_n$.
Then $M$ is identically $1$ on $[a,b)$ and constant on $[b,c)$.
Moreover, if $n=2m+1$, then $M(b)=\FIN(m)$.
\end{lemma}
\begin{proof}
For the last chosen triple $a<b<c$, each $\theta_j$ under
consideration is either nowhere defined or defined on some input
outside column $a$.
In either case it disagrees with $Z_a$ and
all its nonempty restrictions, so every index in $[a,b)$ is minimal.
Moreover, in $I_{2m+1}$,
for every $x\in[b,c)$,
\[
    x\in M
    \iff \varphi_x\neq\varphi_a
    \iff |W_m|<\infty
    \iff m\in\FIN.
\]
Similarly, in $I_{2m}$, for every $x\in(b,c)$,
\[
    x\in M
    \iff \varphi_x\neq\varphi_a
    \iff |V_b|<\infty
    \iff b\in M,
\]
where the last equivalence follows from \Cref{lem:restrict}.
\end{proof}

The role of $\varphi_a$ here is reminiscent of \cite[Lemma~9]{Kinber}. Kinber's assignment of function values at $0$ ensures that the minimality of certain indices can be determined by comparison with a single earlier function. Here, $\varphi_a$ serves this purpose for an entire block of indices.
\subsection{The Requirements}\label{sec:req}
We must at last specify the endpoints of our intervals, so that we can give a computable procedure for each requirement $R_e$.
To do so, we need only consider how often we might have to change our choice of triple, and how.

In $I_n$, we allow for one change of triple for each of the $n$ higher-priority requirements and one for $R_n$ itself.
Since we never reuse a left endpoint, each $\theta_j$ with $2j\leq n$ can cause at most one further change.
So we change triples at most $n+\lfloor n/2\rfloor+2$ times, though the coarser bound $2n+2$ will suffice.

Examining the proof of \Cref{lem:coloring}, we see that we may take its prescribed $d$ to be
\[
    d(p,q,k)=C^{C(k-1)},
\]
where $C=2^{q2^p}$ is the number of truth tables from $2^p$ to $2^q$.

Put $p_0=2$. Given $p_n$, how many available endpoints $\ell_n(r)$ will suffice to choose a triple in $I_n$ and subsequently change our choice of triple $r$ times?

If we never change our choice, three is enough.
Otherwise, we must leave enough endpoints after our initial choice such that another application of \Cref{lem:coloring} will still leave us room to maneuver. Since only requirements $R_e$ with $e\leq n$ act on $I_n$, we will be considering at most $p_n+1$ inputs simultaneously.
Thus we may take
\[
\begin{aligned}
    \ell_n(0)&=3,\\
    \ell_n(r+1)&=3+d(p_n,p_n+1,\ell_n(r)).
\end{aligned}
\]
Finally, put $p_{n+1}=p_n+\ell_n(2n+2)$.

Let $(\Gamma_e)_{e\in\omega}$ be an effective listing of the partial computable procedures for producing truth tables.
We must meet, for each $e$, the requirement
\[
    R_e\colon\Gamma_e\text{ total}\implies\Gamma_e^M\neq D.
\]

Computably assign to each $R_e$ a set $X_e$ of $p_e+1$ fresh inputs, with the $X_e$ pairwise disjoint.
In each $I_n$ we maintain a set $S_n$ of available endpoints, initially $I_n$.
Whenever we choose a triple in $I_n$, we remove the three greatest elements of $S_n$, as they have been chosen.

How does $R_e$ act? Write $X_e=\{x_0<\cdots<x_{p_e}\}$, and suppose that at stage $s\geq e$, the procedure $\Gamma_e$ has produced truth tables for each of these inputs, all of whose queries are below $p_{s+1}$.
Taken together, these induce a truth table
\[
    F_{s+1}\colon 2^{p_{s+1}}\longrightarrow 2^{p_e+1}
\]
given by
\[
    F_{s+1}(\sigma)
    =(\Gamma_e^\sigma(x_0),\ldots,\Gamma_e^\sigma(x_{p_e})).
\]

For $n=s,s-1,\ldots,e$, apply \Cref{lem:coloring} to
$F_{n+1}$ and $S_n$, obtaining a truth table
\[
    F_n\colon 2^{p_n}\longrightarrow 2^{p_e+1}
\]
and an $H\subseteq S_n$ of maximum possible cardinality.
Replace $S_n$ by $H$ and choose a new triple in $I_n$.

Finally, since $F_e$ takes at most $2^{p_e}$ distinct values, choose
\[
    \tau\in 2^{p_e+1}\setminus\operatorname{ran}F_e
\]
and enumerate into $D$ precisely those $x_i$ with $\tau(i)=1$.
This completes the action of $R_e$.

\subsection{The Stage Construction}
Leave $\varphi_0$ nowhere defined and let $\varphi_1$ be the total zero function.

At stage $s$, proceed as follows.
\begin{enumerate}
    \item Initialize $I_s$ by setting $S_s=I_s$ and choosing
    a triple in $I_s$.

    \item In order of increasing $e\leq s$, for each $R_e$ which has not yet acted, check if $\Gamma_e$ has produced truth tables for every input in $X_e$, all of whose queries are below $p_{s+1}$. If so, let $R_e$ act.

    \item For each $j\leq s$ which has not yet recorded a column, search for the least $x\leq s$ such that $\theta_{j, s}(x)\halts$.
    If such an $x$ is found, write $x=\langle d, i\rangle$ and record column $d$ for $\theta_j$.
    Then for each $n\leq s$, if the left endpoint of the current triple in $I_n$ has been recorded for some $j$ with $2j\leq n$, choose a new triple in $I_n$ whose left endpoint is not recorded for any such $j$. Repeat as necessary.

    \item For each $n\leq s$, let $a<b<c$ be the currently
    chosen triple in $I_n$, and put
    \[
        r=\begin{cases}
            |W_{m,s}| & \text{if } n=2m+1,\\
            |V_{b,s}| & \text{if } n=2m.
        \end{cases}
    \]

    If $n=2m$, for each $y\leq s$ such that $\theta_{m,s}(y)\halts$, put
\[
    \varphi_x(y)=\theta_{m,s}(y)
\]
for $x=p_{n+1}-1$ and for every $x$ which has ever been the middle element of a chosen triple in $I_n$ (including the currently chosen one).

At each remaining index $x\in I_n$, proceed similarly with the function indicated below.
    \[
        \begin{cases}
            \varphi_0 & x<a,\\
            Z_a & x=a,\\
            Z_{a,x} & a<x<b,\\
            Z_{a,x+r} & b\leq x<c,\\
            \varphi_1 & c\leq x.
        \end{cases}
    \]
\end{enumerate}
\subsection{Verification}

\begin{claim}\label[claim]{triplessettle}
In each $I_n$, we can always computably choose a new triple when required, and our choice eventually settles.
\end{claim}

\begin{proof}
Fix $n$. As detailed in \Cref{sec:req}, we will change triples in $I_n$ at most $2n+2$ times.

Suppose that immediately before choosing a triple, $|S_n|\geq\ell_n(r+1)$.
After removing the three greatest elements of $S_n$, we have at least
\[
    \ell_n(r+1)-3=d(p_n,p_n+1,\ell_n(r))
\]
available endpoints remaining.
Thus even if we next apply \Cref{lem:coloring}, we will have at least $\ell_n(r)$ available endpoints from which to choose the next triple.

Initially $|S_n|=\ell_n(2n+2)$, so by induction, when we need to change our triple for the $k$th time, we will still have at least $\ell_n(2n+2-k)$ endpoints to choose from. In particular, even if we make all $2n+2$ changes, we still have at least $\ell_n(0)=3$ endpoints available for our final choice.
\end{proof}

\begin{claim}\label[claim]{cl:acceptable}
$\varphi$ is acceptable.
\end{claim}

\begin{proof}
Fix $n$. While our chosen triple is $a < b < c$, the only changes to our assignments arise from increases in $r$, which merely extend the functions $Z_{a,x+r}$.

Suppose we replace $a<b<c$ with $a'<b'<c'<a$. For $x\in[p_n,a)$, we have so far left all $\varphi_x$ nowhere defined, so we are free to make new assignments for indices in $[a', a)$.
Moreover, since
\[
    Z_{a,k}\prec Z_a\prec\varphi_1,
\]
we can extend $\varphi_x$ to $\varphi_1$ for every $x\in[a,c)$ at which we have been enumerating $Z_a$ or one of its restrictions. For $n=2m$, we continue to copy $\theta_m$ at $b$, at $p_{n+1}-$, and at the middle indices of all previously abandoned triples in $I_n$.

By \Cref{triplessettle}, we can always (effectively) choose a new triple when required. Moreover, as detailed in the proof of \Cref{lem:restrict}, the enumeration of $V_{b,s}$ depends only on the enumeration of $\varphi$ through the preceding stage. Hence $\varphi$ is a computable numbering. For every $m$, $\theta_m$ is coded at index $p_{2m+1}-1$, so as the $p_n$ are computable, $\varphi$ is acceptable.
\end{proof}

\begin{claim}\label[claim]{FIN}
For each $n$, \Cref{eq:cases} holds for the last triple chosen in $I_n$. Moreover, $\FIN\leq_{\mathrm{wtt}}M$.
\end{claim}

\begin{proof} Fix $n$. By \Cref{triplessettle}, let $a<b<c$ be the last triple chosen in $I_n$.

Every index in $[p_n,a)$ duplicates $\varphi_0$.
Every index in $[c,p_{n+1})$ duplicates $\varphi_1$ except in the $n=2m$ case, where the last index and all previously chosen middle indices duplicate $\varphi_b=\theta_m$. Altogether, none of the indices in $[c, p_{n+1})$ is minimal, so $M\cap I_n\subseteq[a,c)$ and \Cref{eq:cases} follows from \Cref{lem:triple}.

Since we never reuse a left endpoint, \eqref{eq:cases} guarantees that the procedure described at the end of \Cref{sec:MIN} finds the last triple $a<b<c$ chosen in $I_{2m+1}$.
By \Cref{lem:triple}, it therefore returns $M(b)=\FIN(m)$, with use bounded by $p_{2m+2}$.
\end{proof}

\begin{claim}\label[claim]{cl:requirements} 
Every $R_e$ is satisfied, so that $D\not\leq_{\mathrm{tt}}M$.
\end{claim}

\begin{proof}
Fix $e$ and suppose that $\Gamma_e$ is total.
Since $X_e$ is finite and the $p_s$ are unbounded, $R_e$ eventually acts at some stage $s$.
Let $F_{s+1}$ be the truth table induced by $\Gamma_e$ on $X_e$, and $F_e,\ldots,F_s$ the truth tables obtained by successive applications of \Cref{lem:coloring}.

For each $n\in [e, s]$, let $H_n$ be the set obtained by applying \Cref{lem:coloring} to $F_{n+1}$ and $S_n$ when $R_e$ acts.
As part of that action, $R_e$ replaces $S_n$ by $H_n$ and chooses a new triple in $I_n$.
Since $S_n$ can only shrink thereafter, this and all future triples chosen in $I_n$ consist of elements of $H_n$.

By \Cref{FIN}, $M\cap I_n=[a,b)$ or $M\cap I_n=[a,c)$. By \Cref{lem:coloring}, in either case
\[
    F_{n+1}(M\upto p_{n+1})=F_n(M\upto p_n).
\]

Thus, writing $X_e=\{x_0<\cdots<x_{p_e}\}$, we have
\[
    (\Gamma_e^M(x_0),\ldots,\Gamma_e^M(x_{p_e}))=F_{s+1}(M\upto p_{s+1})=F_s(M\upto p_s)=\cdots=F_e(M\upto p_e).
\]
But since $R_e$ acts only once and the $X_i$
are pairwise disjoint, the $\tau$ chosen by $R_e$ satisfies
\[
    (D(x_0),\ldots,D(x_{p_e}))=\tau\notin\operatorname{ran}F_e.
\]
Hence $\Gamma_e^M\neq D$.
\end{proof}
\begin{proof}[Proof of \Cref{thm:tt-incomplete}]
By \Cref{cl:acceptable}, $\varphi$ is acceptable. Since $D$ is
c.e., $D\leq_1 K$, so by \Cref{cl:requirements}, we have $K\nleq_{\mathrm{tt}}M$.
By \Cref{FIN}, $\FIN\leq_\mathrm{wtt}M$. Since $M\leq_1K'\equiv_1\FIN$, we have $M\equiv_{\mathrm{wtt}}K'$.
\end{proof}
Finally, although $K<_\mathrm{wtt}\MIN_\varphi$ for every acceptable $\varphi$~\cite[Theorems~2.11 and~2.13]{S}, the two sets can enjoy a much more interesting relationship in the truth-table degrees:
\begin{corollary}\label[corollary]{cor:tt-first-jump}
The numbering $\varphi$ of \Cref{thm:tt-incomplete} satisfies
\[
   \MIN_\varphi\perp_{\mathrm{tt}}K,\qquad
   \MIN_\varphi<_{\mathrm{tt}}K',\qquad\text{and}\qquad
   \MIN_\varphi\oplus K\equiv_{\mathrm{tt}}K'.
\]
\end{corollary}
\begin{proof}
Write $M=\MIN_\varphi$. By \Cref{thm:tt-incomplete}, $K\nleq_{\mathrm{tt}}M$ and $M\equiv_T K'>_T K$, establishing the first assertion.

Certainly $M\leq_1 K'$, so if $K'\leq_{\mathrm{tt}}M$, then $K\leq_{\mathrm{tt}}K'\leq_{\mathrm{tt}}M$, contradicting the above. Instead $M<_{\mathrm{tt}}K'$.

Finally, if $A\leq_{\mathrm{wtt}}B$, then $A\leq_{\mathrm{tt}}B\oplus K$ \cite[\S8]{S}, so that $K'\leq_{\mathrm{tt}}M\oplus K\leq_{\mathrm{tt}}K'$.
\end{proof}

\section*{AI Disclosure}
ChatGPT 6.3 (Astra) was extremely helpful for literature search when exploring the history of this problem, and for the revision of the manuscript, including the clarification and refinement of its arguments. In particular, it helped simplify \Cref{lem:coloring} and the structure of the priority argument in \Cref{sec:tt-incomplete}. It was also used to verify the results of this paper in Lean 4, a repository for which can be found \href{https://github.com/DavidJWebb/minimal-indices}{here}.

\section*{Acknowledgements}
The author extends his thanks to Natalie Lydick for helpful comments on grammar and prose editing (always nice to have a human touch, rather than relying purely on the machine!), and Bj\o rn Kjos-Hanssen for assisting with the creation of the Lean repository of these results.

\section*{Appendix}\label{sec:appen}

\begin{proof}[Proof of \Cref{lem:restrict}]
We would like $V_e$ to grow as we obtain evidence that $\varphi_e=\varphi_j$ for some $j<e$.
Of course even if $\varphi_e=\varphi_j$, there is no reason to expect that $\varphi_{e,n}=\varphi_{j,n}$ at any particular stage $n$. But any conflicts between these functions will eventually be resolved, even if new conflicts arise in the meantime.

Put $V_{e, 0} = \{0\}$. At stage $s+1$, put $n$ in $V_e$ for each $n\leq s$ such that
\[
    (\exists j<e)\left[
    \varphi_{e,n}\preceq\varphi_{j,s}
    \ \land\
    \varphi_{j,n}\preceq\varphi_{e,s}
    \right].
\]
This procedure is uniform in $e$.
Moreover, since $\varphi_{i,m}\preceq\varphi_{i,n}$ whenever
$m<n$, if the displayed condition holds for $n$, then it holds
for every $m<n$.
Thus $V_e$ is a nonempty initial segment
of $\omega$.

Suppose first that $e\in\MIN_\varphi$.
For each $j<e$, choose an $x_j$ such that $\varphi_e(x_j)\not\simeq\varphi_j(x_j)$.
Let $N$ be a nonzero stage by which, for each $j<e$, $\varphi_{j, N}(x_j)\halts$ or $\varphi_{e, N}(x_j)\halts$.
Since the other computation can never converge to the same value, no $j<e$ can witness the displayed condition for $n=N$ at any stage $s\geq N$.
Hence $N\not\in V_e$, so $V_e$ is finite.

If instead $e\notin\MIN_\varphi$, fix a $j<e$ such that $\varphi_e=\varphi_j$.
At any stage $n$, both $\varphi_{e,n}$ and $\varphi_{j,n}$ are
finite restrictions of this common function, so $j$ witnesses
the above condition for all sufficiently large $s$.
Hence $V_e = \omega$.
\end{proof}

\bibliographystyle{plain}
\bibliography{ref}

@article{Blum,
  author  = {Blum, Manuel},
  title   = {On the size of machines},
  journal = {Information and Control},
  volume  = {11},
  number  = {3},
  pages   = {257--265},
  year    = {1967},
}

@article{C,
	author = {John Case},
	journal = {Archive for Mathematical Logic},
	number = {5},
	pages = {819--841},
	publisher = {Springer},
	title = {Constructivity Conditions on Immune Sets},
	volume = {64},
	year = {2025}
}

@book{DaH,
	title = {Algorithmic {R}andomness and {C}omplexity},
	publisher = {Springer},
	author = {R. Downey and D. Hirschfeldt},
	year = {2010}
}

@article{FS,
  author  = {Fenner, Stephen and Schaefer, Marcus},
  title = {Bounded Immunity and Btt-Reductions},
  journal = {Mathematical Logic Quarterly},
  volume = {45},
  number = {1},
  pages = {3-21},
  year = {1999},
  doi     = {10.1002/malq.19990450102},
  url     = {https://cse.sc.edu/~fenner/papers/btt.pdf}
}

@article{Kinber,
author = {Kinber, Jefim},
title = {On btt-Degrees of Sets of Minimal Numbers in {G}\"odel Numberings},
journal = {Mathematical Logic Quarterly},
volume = {23},
number = {13--15},
pages = {201--212},
year = {1977}
}

@article{Lachlan75,
URL = {http://www.jstor.org/stable/2040278},
author = {A. H. Lachlan},
journal = {Proceedings of the American Mathematical Society},
number = {2},
pages = {429--434},
publisher = {American Mathematical Society},
title = {w tt-Complete Sets are not Necessarily tt-Complete},
urldate = {2026-12-24},
volume = {48},
year = {1975}
}

@article{Mar77,
  author  = {Marand{\v z}jan, G. B.},
  title   = {On {c}-degrees of sets of minimal indices of algorithms},
  journal = {Izvestiya Akademii Nauk Armyanskoi SSR. Matematika},
  volume  = {12},
  number  = {2},
  year    = {1977},
  pages   = {130--137},
  note    = {In Russian, with an English summary},
  url     = {https://arar.sci.am/dlibra/publication/122254/edition/111153}
}

@inproceedings{Mar79,
  author    = {Marand{\v z}jan, G. B.},
  title     = {On the sets of minimal indices of partial recursive functions},
  editor    = {Be{\v c}v{\'a}{\v r}, Ji{\v r}{\'i}},
  booktitle = {Mathematical Foundations of Computer Science 1979},
  series    = {Lecture Notes in Computer Science},
  volume    = {74},
  pages     = {372--374},
  publisher = {Springer},
  address   = {Berlin, Heidelberg},
  year      = {1979},
  doi       = {10.1007/3-540-09526-8_35}
}

@article{Meyer,
title = {Program size in restricted programming languages},
journal = {Information and Control},
volume = {21},
number = {4},
pages = {382-394},
year = {1972},
issn = {0019-9958},
doi = {https://doi.org/10.1016/S0019-9958(72)90592-X},
url = {https://www.sciencedirect.com/science/article/pii/S001999587290592X},
author = {Albert R. Meyer},
}

@article{S,
	author = {Marcus Schaefer},
	doi = {10.1007/s001530050112},
	journal = {Archive for Mathematical Logic},
	number = {8},
	pages = {521--548},
	publisher = {Springer},
	title = {A Guided Tour of Minimal Indices and Shortest Descriptions},
	volume = {37},
	year = {1998}
}

@book{Soare,
  author    = {Soare, Robert I.},
  title     = {{Turing} Computability: Theory and Applications},
  publisher = {Springer},
  year      = {2016},
}

@article{ST,
  author  = {Stephan, Frank and Teutsch, Jason},
  title   = {An incomplete set of shortest descriptions},
  journal = {The Journal of Symbolic Logic},
  year    = {2012},
  volume  = {77},
  number  = {1},
  pages   = {291--307},
  doi     = {10.2178/jsl/1327068704},
  url     = {https://people.cs.uchicago.edu/~teutsch/papers/sd.pdf}
}

@article{T,
title = {On the Turing degrees of minimal index sets},
journal = {Annals of Pure and Applied Logic},
volume = {148},
number = {1},
pages = {63-80},
year = {2007},
issn = {0168-0072},
doi = {https://doi.org/10.1016/j.apal.2007.07.003},
url = {https://www.sciencedirect.com/science/article/pii/S0168007207000620},
author = {Jason Teutsch},
}

@article{TZ,
author = {Teutsch, Jason and Zimand, Marius},
title = {A Brief on Short Descriptions},
year = {2016},
issue_date = {March 2016},
publisher = {Association for Computing Machinery},
address = {New York, NY, USA},
volume = {47},
number = {1},
issn = {0163-5700},
url = {https://doi.org/10.1145/2902945.2902957},
doi = {10.1145/2902945.2902957},
journal = {SIGACT News},
month = mar,
pages = {42–67},
numpages = {26}
}

@phdthesis{DJW,
author = {D. J. Webb},
title = {On New Notions of Algorithmic Dimension, Immunity, and Medvedev Degree},
	school		= {University of Hawai'i at M{\=a}noa},
	year		= {2022},
    note = {\url{https://arxiv.org/pdf/2209.05659.pdf}}
}

\end{document}